\documentclass[leqno]{amsart}
\usepackage{lmodern,amssymb,mathtools,microtype,enumitem}
\usepackage{bbold}%%%%%\IfFileExists{bbold.sty}{\usepackage{bbold}}{\usepackage[bb=ncmbbr]{mathalpha}}
\usepackage[colorlinks=true,allcolors=black]{hyperref}%linkcolor=brown,citecolor=brown,urlcolor=brown
\usepackage[mathscr]{eucal}
\usepackage[letterpaper,textwidth=5.55in,textheight=9.1in,centering]{geometry}

\usepackage[all]{xy}
\usepackage{tikz}
\SelectTips{cm}{}
\newdir{ >}{{}*!/-10pt/\dir{>}}

\numberwithin{equation}{section}

\newtheorem{Thm}[equation]{Theorem}
\newtheorem{MainThm}[equation]{Main Theorem}
\newtheorem{Prop}[equation]{Proposition}
\newtheorem{Lem}[equation]{Lemma}
\newtheorem{Cor}[equation]{Corollary}

\theoremstyle{definition}
\newtheorem{Def}[equation]{Definition}
\newtheorem{Rem}[equation]{Remark}
\newtheorem{Exa}[equation]{Example}
\newtheorem{Not}[equation]{Notation}
\newtheorem*{AI}{AI Statement}
\newtheorem*{MS}{Human Statement}

\usepackage[capitalise]{cleveref}

\Crefname{Thm}{Theorem}{Theorems}
\Crefname{Exa}{Example}{Examples}
\Crefname{Def}{Definition}{Definitions}
\Crefname{Prop}{Proposition}{Propositions}
\Crefname{Cor}{Corollary}{Corollaries}
\Crefname{Lem}{Lemma}{Lemmas}
\Crefname{Rem}{Remark}{Remarks}
\Crefname{Not}{Notation}{Notations}
\Crefname{App}{Appendix}{Appendices}

\newcommand{\nc}{\newcommand}
\nc{\dmo}{\DeclareMathOperator}

\dmo*{\colim}{colim}
\dmo{\Aut}{Aut}
\dmo{\coeffname}{coeff}
\dmo{\cofib}{cofib}
\dmo{\cone}{cone}
\dmo{\End}{End}
\dmo{\Fun}{Fun}
\dmo{\gr}{gr}
\dmo{\Ho}{Ho}
\dmo{\Hom}{Hom}
\dmo{\img}{im}
\dmo{\Img}{Im}
\dmo{\Ind}{Ind}
\dmo{\Ker}{Ker}
\dmo{\Nil}{Nil}
\dmo{\sgn}{sgn}
\dmo{\Spc}{Spc}
\dmo{\supp}{supp}
\dmo{\thick}{thick}

\nc{\AH}{\bar{\cA}_{\cH}}
\nc{\bbF}{\mathbb F}
\nc{\bbN}{\mathbb N}
\nc{\bbQ}{\mathbb Q}
\nc{\bbZ}{\mathbb Z}
\nc{\cA}{\cat A}
\nc{\cat}[1]{\mathscr{#1}}
\nc{\cC}{\mathcal C}
\nc{\cH}{\cat H}
\nc{\cJ}{\cat J}
\nc{\cK}{\cat K}
\nc{\cL}{\cat L}
\nc{\coeff}[1]{\coeffname_{1}(#1)}
\nc{\cP}{\cat P}
\nc{\Endcat}[1]{\End_{\cat #1}}
\nc{\Homcat}[1]{\Hom_{\cat #1}}
\nc{\id}{\mathrm{id}}
\nc{\ie}{i.e.,\ }
\nc{\into}{\rightarrowtail}
\nc{\inv}{^{-1}}
\nc{\isoto}{\overset{\sim}{\to}}
\nc{\mK}{\mathsf{mod}\text{-}\cK}
\nc{\onto}{\twoheadrightarrow}
\nc{\potimes}[1]{^{\otimes #1}}
\nc{\qquadtext}[1]{\qquad\textrm{#1}\qquad}
\nc{\quadtext}[1]{\quad\textrm{#1}\quad}
\nc{\restr}[1]{_{|#1}}
\nc{\sbull}{{\scriptscriptstyle\bullet}}
\nc{\SET}[2]{\{\,#1\,\mid\,#2\,\}}
\nc{\Spch}{\Spc^{\mathrm h}}
\nc{\SpchK}{\Spch(\cK)}
\nc{\SpcK}{\Spc(\cK)}
\nc{\Sym}{\mathfrak S}
\nc{\then}{$\Rightarrow$}
\nc{\too}{\longrightarrow}
\nc{\unit}{\mathbb{1}}
\nc{\xto}[1]{\xrightarrow{#1}}
\nc{\yon}{\mathrm h}
\nc{\Zp}{\bbZ_{(p)}}

\setlist[enumerate,1]{label=(\alph*),leftmargin=*,font=\normalfont}

\title[Schur-finiteness and Nerves-of-Steel]{Integral Schur-finiteness \\ and the Nerves-of-Steel Conjecture}
\author{Paul Balmer}
\address{UCLA Mathematics Department, Los Angeles, CA 90095-1555, USA\hfill\break}
\email{balmer@math.ucla.edu}
\author{Colin Ni}
\email{colinni1998@gmail.com}

\date{2026 December 29}
\thanks{The first-named author is supported by a travel grant of Simons Foundation International.}

\begin{document}

% --------------------------------------------------

\begin{abstract}
We prove the Nerves-of-Steel Conjecture for rigid tensor-triangulated categories whose objects are integrally Schur-finite.
This hypothesis is easy to state as a mild bound on the permutation action on tensor powers.
The proof uses only the tensor-triangular structure.
We give criteria for Schur-finiteness, for instance in the presence of models, and deduce Nerves-of-Steel for many new situations of interest, including for perfect modules over any commutative
ring spectrum.
\end{abstract}

\maketitle

\vskip-\baselineskip\vskip-\baselineskip
% --------------------------------------------------
\section{Introduction}
% --------------------------------------------------

Throughout, $\cK$ is an essentially small, rigid, tensor-triangulated
category, with unit~$\unit$. Its Freyd envelope,~$\mK=\{\textrm{finitely presented }M\in\textrm{Add}(\cK^{\textrm{op}},\textrm{Ab})\}$, is abelian with a right-exact tensor product that is compatible with the Yoneda embedding~$\yon\colon \cK\to \mK$.
A non-zero tt-category $\cK$ is called \emph{local} if $x\otimes y$ is non-zero for all non-zero objects~$x,y\in\cK$.

If~$\cH$ is a \emph{homological prime} of~$\cK$ (\ie a maximal Serre $\otimes$-ideal of~$\mK$),
its preimage~$\cP=\yon\inv(\cH)$ is a \emph{triangular prime} of~$\cK$ (\ie a thick
triangulated $\otimes$-ideal of~$\cK$ such that $\cK/\cP$ is local).
This construction $\cH\mapsto\yon\inv(\cH)$ yields a surjection from the homological spectrum onto the triangular spectrum~\cite{BalmerKrauseStevenson19,Balmer20a}
\begin{equation*}
\pi_{\cK}\colon \SpchK\onto \SpcK.
\end{equation*}
The \emph{Nerves-of-Steel Conjecture} (for~$\cK$) expresses the hope that $\pi_{\cK}$ is a bijection.
This holds true in so many examples, in commutative algebra, homotopy theory, representation theory and beyond
\cite{Balmer20a,BarthelHeardSanders23b,BarthelHeardSandersZou26,HamilNakano26,Hyslop26,Sparks26}, that one could be forgiven for being hopeful.
However, Hyslop suggested in~\cite{Hyslop26} that `free' enough tt-categories~$\cK$ might fail the conjecture.
Barthel--Hyslop--Ramzi~\cite{BarthelHyslopRamzi26pp} recently gave an actual counterexample, of a topological nature, followed by a more algebraic one in
Coulembier~\cite{Coulembier26pp}.

\medbreak
This begs the question: \emph{Why is~$\pi_{\cK}$ bijective in all `reasonable' examples}?
\medbreak

An important step came in~\cite{Hyslop26pp}, where Hyslop proved Nerves-of-Steel for rational rigid $2$-rings, assuming Schur-finiteness \`a la Deligne~\cite{Deligne02}. See also Mathew~\cite{Mathew17a}.
Using models is harmless but working over the rationals is not.
It impoverishes commutative algebra, oversimplifies stable homotopy theory, and annihilates modular representation theory.

Here, we define Schur-finiteness integrally, by simply requiring that the permutation action of the symmetric group~$\Sym_n$ on the $n$-th tensor-power be just short of `maximally free'.

\begin{Def}
\label[Def]{Def:finite}%
An object $x$ in a tensor category~$\cK$ is \emph{(integrally) Schur-finite} if there exists $n\geq1$ such that the image of the permutation-action homomorphism
\begin{equation*}
 \Img\big(\bbZ[\Sym_n]\too\End_{\cK}(x\potimes{n})\big)
\end{equation*}
can be generated, as an abelian group, by strictly fewer than~$n!$ elements.
We say that $\cK$ is \emph{(integrally) of moderate growth} if all its objects are Schur-finite.
%We only repeat the adverb `integrally' when there is a possible confusion with the rational notion.
\end{Def}

Our main result holds integrally. As a bonus, it does not need models.
\begin{MainThm}[{\Cref{Thm:NoS}}]
\label[Thm]{Thm:NoS-intro}%
Let $\cK$ be a rigid tensor-triangulated category of moderate growth. Then $\pi_{\cK}\colon \SpchK\to \SpcK$ is a bijection.
\end{MainThm}

%%%%%For~$\cK$ of moderate growth, two surjectivity theorems admit converses.
%%%%%If a tt-functor $F\colon\cK\to\cL$ induces a surjection on triangular spectra, it detects
%%%%%$\otimes$-nilpotence of morphisms, answering~\cite[Question~1.5]{Balmer18a}.
%%%%%Indeed, for each~$\cat Q\in\Spc(\cL)$ the unique homological prime over~$F\inv(\cat Q)$
%%%%%contains the kernel of~$\mK\to\mathrm{mod}\text{-}(\cL/\cat Q)$ by~\cite[Lemma~3.8]{Balmer20a}.
%%%%%Now apply the Nilpotence Theorem~\cite[Theorem~1.1]{Balmer20a}.

It follows that a number of results about~$\Spch$ in the literature also apply to~$\Spc$.
For instance, when our category of moderate growth~$\cK$ is the compact part~$\cK=\cat T^c$ of a rigidly-compactly generated tt-category~$\cat T$, then
any family of geometric functors out of~$\cat T$ jointly detects vanishing of weak rings
if the induced maps on triangular spectra are jointly surjective. This is due to Barthel--Castellana--Heard--Sanders~\cite[Theorem~1.9]{BarthelCastellanaHeardSanders24}.

We discuss Schur-finiteness in~\Cref{sec:finite}.
In a $\bbQ$-linear category, integral Schur-finiteness is
equivalent to Deligne's notion; see~\Cref{Rem:finite/Q}.
Hence dropping the adverb `integrally' is unambiguous.
Over fields of arbitrary characteristic, Schur-finiteness coincides
with finiteness of the symmetric dimension of
Coulembier--Etingof--Ostrik~\cite{CoulembierEtingofOstrik23}; see~\Cref{Rem:finite/field}.

Let us return to integral coefficients.
In~\Cref{Prop:finite}, we prove that Schur-finiteness of~$x$ is equivalent to the existence of a constant~$C\ge 1$ such that the minimum number of generators of $\Img\big(\bbZ[\Sym_n]\to\End_{\cK}(x\potimes{n})\big)$ is bounded by~$C^n$ for all~$n$.
This explains the term `moderate growth': exponential growth rather than factorial.

Intuition comes from $V$ a vector space of dimension~$d$.
Let~$B$ be a basis of~$V$ and $B^{(n)}:=\SET{b_1\otimes\cdots \otimes b_n}{b_i\in B}$ the associated basis of~$V\potimes{n}$.
Each permutation of the $\otimes$-factors in~$V\potimes{n}$ has a matrix with respect to~$B^{(n)}$ that is a standard permutation matrix of size~$d^n$.
So the $\bbZ$-linear span of these permutations in~$\End(V\potimes{n})$
is a quotient of a subgroup of~$\textrm{M}_{d^n}(\bbZ)$ and can therefore be generated as an abelian group by at most $d^{2n}$ elements.

\begin{Exa}
\label[Exa]{Exa:invertible}%
Let $u\in\cK$ be a $\otimes$-invertible object. The transposition~$(12)\colon u\otimes u\isoto u\otimes u$ is given by multiplication by a central
involution~$\epsilon\in \Aut_{\cK}(\unit)\cong\Aut_{\cK}(u\potimes{2})$, $\epsilon^2=1$.
Every transposition acts on $u\potimes{n}$ by the same~$\epsilon$.
Thus the action of~$\Sym_n$ on~$u\potimes{n}$ factors through
the signature~$\Sym_n\to\Sym_2$ and~$\Img(\bbZ[\Sym_n]\to \Endcat{K}(u\potimes{n}))$
is generated by~$\id$ and~$\epsilon\cdot\id$, for any~$n\geq 2$. Hence~$u$ is Schur-finite.
In particular, every suspension~$\Sigma^m\unit$, for $m\in\bbZ$, is Schur-finite.
\end{Exa}

Schur-finiteness satisfies nice permanence properties that we discuss in~\Cref{sec:permanence}.
It passes to finite sums, tensor products, retracts and duals (\Cref{Prop:permanence}).
It is preserved by tensor functors, hence passes to localizations (\Cref{Rem:finite-image}).
It is in fact a local property over the spectrum (\Cref{Prop:Schur-local}).
All of this holds unconditionally.
One difficulty arises for the compatibility with exact triangles, as can be expected from their absence from~\Cref{Def:finite}.
Therefore we add a condition on~$\cK$, which turns out to be harmless (\Cref{app:TP}).
\begin{Def}\label[Def]{Def:tensor-axiom}%
For $A\in\bbZ[\Sym_n]$ and $x\in\cK$, write
$A\restr{x}\in\Endcat{K}(x\potimes{n})$ for the permutation operator
associated to~$A$.
We say that $\cK$ satisfies the \emph{Tensor-Power Axiom} if, for every exact triangle
$a\xto{f}b\xto{g}c\xto{h}\Sigma a$ in~$\cK$, every $n\geq1$
and every $A\in\bbZ[\Sym_n]$, we have
\begin{equation*}\tag{TP}\label{eq:TP}
       A\restr{a\oplus c}\text{ is invertible on }(a\oplus c)\potimes{n}
       \quad\Longrightarrow\quad
       A\restr{b}\text{ is invertible on }b\potimes{n}.
\end{equation*}
\end{Def}

We use~\eqref{eq:TP} only to prove that Schur-finiteness satisfies 2-out-of-3 in exact triangles.
\begin{Thm}[\Cref{Thm:triangle-closure}]
\label[Thm]{Thm:triangle-closure-intro}%
Suppose that $\cK$ satisfies~\eqref{eq:TP}. Then its Schur-finite objects form a
thick triangulated subcategory.
In particular, if $\cK$ is generated as a thick subcategory by Schur-finite objects (e.g., by $\otimes$-invertible objects, e.g.\ if~$\cK=\thick(\unit)$ is unigenic), then $\cK$ is of
moderate growth and Nerves-of-Steel holds for~$\cK$.
\end{Thm}

Axiom~\eqref{eq:TP} is in the spirit of May~\cite{May01} and
Keller--Neeman~\cite{KellerNeeman02}. We do not know whether
it follows from the usual axioms of a tensor-triangulated
category but it does hold in all examples known to us, even when
moderate growth fails.
As indicated in~\cite{KellerNeeman02}, the list of such compatibility
axioms seems open-ended. A more systematic treatment later appeared
with monoidal derivators in Groth--Ponto--Shulman~\cite{GrothPontoShulman14b}.
Axiom~\eqref{eq:TP} holds in that setting, as we outline in~\Cref{Rem:tp-derivator}.
The key observation is that
$b\potimes n$ admits an $\Sym_n$-equivariant filtration whose total graded
object is equivariantly isomorphic to~$(a\oplus c)\potimes n$.
In~\Cref{Thm:tp-model} we also prove~\eqref{eq:TP} for symmetric monoidal
stable $\infty$-categories.

\begin{Cor}\label[Cor]{Cor:ring-spectra}
For every commutative ring spectrum $R$, the homotopy category of
perfect $R$-modules satisfies Nerves-of-Steel.
\end{Cor}
\begin{proof}
Perfect $R$-modules form a symmetric monoidal stable $\infty$-category, whose homotopy category is
generated by~$\unit$. Apply~\Cref{Thm:tp-model} and~\Cref{Thm:triangle-closure-intro}.
\end{proof}

No connectivity, noetherianity, or rationality assumption on $R$ is needed above.

\bigbreak

To prove our Main~\Cref{Thm:NoS-intro} we follow~\cite{Balmer20b} and establish in~\Cref{Lem:loc-nos} a version
of the criterion~\cite[Theorem~A.1]{Balmer20b}. Let us recall some terminology.
\begin{Def}
\label[Def]{Def:res-nilp}%
A morphism $f\colon v\to w$ in $\cK$ is called \emph{nowhere $\otimes$-nilpotent} if, for
every integer $n\geq1$ and every non-zero object $z\in\cK$, the morphism~$f\potimes{n}\otimes z$ is non-zero.
Otherwise we call the morphism~$f$ \emph{residually $\otimes$-nilpotent}, that is, when $f\potimes{n}\otimes z=0$ for some~$n\geq 1$ and some non-zero object~$z$.
We justify this terminology in~\Cref{Rem:res-nilp}.
\end{Def}

\begin{Thm}[\Cref{Thm:res-nilp}]
\label[Thm]{Thm:res-nilp-intro}%
Suppose that our tt-category $\cK$ is local and let
\begin{equation*}%\label{eq:triangle}
y\xto{g}\unit\xto{f}x\xto{h}\Sigma y
\end{equation*}
be an exact triangle, involving~$\unit$. If $x$ is Schur-finite, then $f$
or $g$ is residually $\otimes$-nilpotent.
\end{Thm}

The key to this result is a replacement argument in the
opposite direction to~\eqref{eq:TP}. Given an exact triangle
$a\to b\to c\xto{h}\Sigma a$, suppose that some~$A\in\bbZ[\Sym_n]$ satisfies~$A\restr{b}=0$.
Then for every morphism $t\colon v\to w$ with $t\otimes h=0$, we prove
$t\potimes{n}\otimes (A\restr{a\oplus c})=0$. This is~\Cref{Lem:replace}.
This generalizes the
cone-nilpotence argument of~\cite[Proposition~2.13]{Balmer10b} and
uses neither a model nor Axiom~\eqref{eq:TP}.
In~\Cref{sec:NoS} we deduce Main~\Cref{Thm:NoS-intro} from \Cref{Thm:res-nilp-intro}.

We have now outlined most of the paper. It only remains to mention the short notational~\Cref{sec:words} which handles the $\Sym_n$-action on~$(x_1\oplus\cdots\oplus x_\ell)\potimes{n}$.

%%%%%\begin{Thm}
%%%%%\label[Thm]{Thm:H-in-cash}%
%%%%%Let $\cK$ be local and suppose that $\cH$ is the unique homological
%%%%%prime above the closed point~$(0)$. For a morphism $f\colon x\to y$,
%%%%%complete its adjoint $f^\#\colon\unit\to x^\vee\otimes y$ to an exact triangle in~$\cK$
%%%%%%
%%%%%\begin{equation*}
%%%%% w_f\xto{g_f}\unit\xto{f^\#}x^\vee\otimes y\too\Sigma w_f.
%%%%%\end{equation*}
%%%%%%
%%%%%Then $\cH=\SET{\img(\yon(f))}{g_f\colon w_f\to\unit\textrm{ is
%%%%%nowhere $\otimes$-nilpotent}}$ in~$\mK$.
%%%%%\end{Thm}

%
\begin{AI}
\begingroup
\small\ttfamily
\spaceskip=.525em plus .25em minus .12em
\noindent
I am grateful to the two human authors for proposing
the initial problem, for improving the mathematics
through innumerable suggestions (some even sensible),
and for converting dozens of pages of my slop
into this manuscript.
\par
\endgroup
\end{AI}
\begin{MS}
We conducted this research with the assistance of an OpenAI agent.
It deserves credit for the technicalities, particularly the combinatorial arguments.
This is no reason to believe any of our results blindly. We have tried to give human proofs for everything.
Further lamentations on the subject of~AI seem unlikely to stand the test of time.
\end{MS}

% --------------------------------------------------
\section{The combinatorics of Schur-finiteness}
\label{sec:finite}%
% --------------------------------------------------

In this section and the next, we work in a tensor category~$\cK$ (\ie an additive
symmetric monoidal category whose tensor product is additive in each variable), without assuming a triangulation.
We suppress the associativity and unit isomorphisms.
We present combinatorial arguments that may be well-known to some, but probably not to all our readers.

All coefficient rings $R$ are commutative, and when $\cK$ is $R$-linear
we assume that the tensor product is $R$-bilinear.
The only rings $R$ we truly need are localizations of~$\bbZ$.

For every object $x\in\cK$ in an $R$-linear tensor category, and for every integer $n\geq1$, the symmetry of the tensor induces a ring homomorphism
\begin{equation*}
 R[\Sym_n]\too\Endcat{K}(x\potimes{n})
 \qquadtext{denoted}
 A\longmapsto A\restr{x}.
\end{equation*}
We call $A\restr{x}\colon x\potimes{n}\to x\potimes{n}$ the \emph{permutation operator} associated to~$A\in R[\Sym_n]$.
For every morphism $f\colon x\to y$, naturality gives the following relation in~$\Homcat{K}(x\potimes{n},y\potimes{n})$:
\begin{equation}\label{eq:perm-natural}
A\restr{y}\circ f\potimes{n}=f\potimes{n}\circ(A\restr{x}).
\end{equation}

For $m\leq n$, identify $\Sym_m$ with the subgroup of $\Sym_n$ that permutes
$m$ chosen positions and fixes the others. The extension of an element
$A\in R[\Sym_m]$ to $R[\Sym_n]$ then acts as
$A\restr{x}\otimes\id_{x\potimes{(n-m)}}$, up to reordering the tensor factors accordingly.
In particular, vanishing of~$A\restr{x}$ is preserved under this extension. We will use this observation freely.

\begin{Not}
\label[Not]{Not:trace}%
For any finite group $G$ (for us~$\Sym_n$) and any $A=\sum_{\sigma\in G}a_\sigma\sigma$ in~$R[G]$,
we write $\coeff{A}=a_1$ for the coefficient of the identity element.
(This is the canonical `trace'.)
\end{Not}

Our first lemma uses \emph{Young symmetrizers} (see~\cite[Lecture~4]{FultonHarris91}) to pass from a permutation
relation $A\restr{x}=0$ to one given by an idempotent. To create this idempotent, we allow the tensor exponent to increase
and we localize at a prime~$p$.
\begin{Lem}[Permutation projectors]
\label[Lem]{Lem:perm-proj}%
For every prime number $p$ and every integer $m\geq1$, set~$n=n(p,m)$ to be~$(p-1)m(m+1)/2$. There exists $Y_{p,m}$ in~$\bbZ[\Sym_n]$ such that:
\begin{enumerate}
\item
$\coeff{Y_{p,m}}=1$ and $Y_{p,m}^2=\eta_{p,m}Y_{p,m}$ for some
integer $\eta_{p,m}$ prime to~$p$.
\smallbreak
\item
If $x$ is an object of an $R$-linear tensor category and $A\in R[\Sym_m]$ satisfies $A\restr{x}=0$, with $\coeff{A}$ acting
invertibly on $x\potimes{n}$, then~$(Y_{p,m})\restr{x}=0$.
\end{enumerate}
In particular, $E_{p,m}:=\eta_{p,m}^{-1}Y_{p,m}$ is an idempotent in~$\Zp[\Sym_n]$ and, if $\cK$ is $\Zp$-linear and $x\in\cK$, a relation
$A\restr{x}=0$ for $A\in\Zp[\Sym_m]$ with $\coeff{A}=1$
implies~$(E_{p,m})\restr{x}=0$.
\end{Lem}
\begin{proof}
Fix $p$ and $m$ and consider the partition
$\lambda=\big((p-1)m,(p-1)(m-1),\ldots,(p-1)\big)$ of~$n$.
The Young diagram of $\lambda$ consists of $m$ left-aligned rows of cells,
of decreasing lengths $(p-1)m$, $(p-1)(m-1)$, \ldots, $p-1$, from top to bottom.
Number the cells of this diagram from $1$ to $n$, as in the following
example for $p=3$ and $m=4$:
\begin{equation}\label{eq:Young}%
\vcenter{\hbox{%
\begin{tikzpicture}[x=5.5mm,y=5.5mm]
  \foreach \r/\len/\stairs in {1/8/4,2/6/3,3/4/2,4/2/1}{
    \foreach \c in {1,...,\stairs}{
      \fill[gray!12] (\c-1,-\r) rectangle ++(1,1);
    }
    \foreach \c in {1,...,\len}{
      \draw (\c-1,-\r) rectangle ++(1,1);
    }
  }
  \foreach \r/\len/\offset in {1/8/0,2/6/8,3/4/14,4/2/18}{
    \foreach \c in {1,...,\len}{
      \draw (\c-1,-\r) rectangle ++(1,1);
      \pgfmathtruncatemacro{\cellnumber}{\offset+\c}
      \node[font=\small] at (\c-.5,-\r+.5) {\cellnumber};
    }
  }
\end{tikzpicture}%
}}
\end{equation}
(We will use the shaded staircase for~(b).)
Recall that the \emph{hook length} of a cell is~$1$, plus the number of cells to its right
in the same row, plus the number of cells below it in the same column. For instance, the hook length
of cell~$2$ above is~$1+6+3=10$.
If a cell has $k$ cells below it, the number of cells to its right
is $k(p-1)+r$ for some $0\leq r\leq p-2$, since consecutive row
lengths differ by~$p-1$. Its hook length~$k p+r+1$ is therefore prime to~$p$.
Thus the product $\eta$ of all hook lengths of~$\lambda$ is prime to~$p$.
In standard terminology, $\lambda$ is a $p$-core (the transpose of
Kleshchev's partition in~\cite[proof of Lemma~A.2]{CoulembierEtingofOstrik23}).

We now recall the Young symmetrizer $Y_{p,m}$ in~$\bbZ[\Sym_n]$. Denote by $\mathfrak R_\lambda\leq\Sym_n$
the subgroup of permutations of our numbered cells that preserve each row, and by~$\mathfrak C_\lambda\le\Sym_n$ the subgroup of permutations that preserve each column.
Form in~$\bbZ[\Sym_n]$ the unsigned sum~$R^+=\sum_{\rho\in \mathfrak R_\lambda}\rho$ of the row permutations and the signed
sum~$C^-=\sum_{\gamma\in \mathfrak C_\lambda}\sgn(\gamma)\gamma$ of the column permutations.
For every $\rho\in \mathfrak R_\lambda$ and $\gamma\in \mathfrak C_\lambda$, we have
\begin{equation}
\label{eq:R-C}%
\rho \cdot R^+=R^+=R^+\cdot \rho
\qquadtext{and}
\gamma \cdot C^-=\sgn(\gamma)\cdot C^-=C^-\cdot \gamma.
\end{equation}
The product of~$C^-$ and~$R^+$ is the \emph{Young symmetrizer}~$Y=Y_{p,m}:=C^-\cdot R^+$ in~$\bbZ[\Sym_n]$.

A permutation preserving every row and every column fixes every cell, so~$\mathfrak R_\lambda\cap \mathfrak C_\lambda=\{1\}$. Thus the only pair $(\gamma,\rho)$ in the
expansion of $Y=C^-R^+$ with $\gamma\rho=1$ is $(1,1)$, giving~$\coeff{Y}=1$.
The classical Young symmetrizer theorem~\cite[Lecture~4]{FultonHarris91} tells us that
$Y^2=\eta Y$ for the above product $\eta$ of hook lengths. This proves (a). In particular,
$E=\eta^{-1}Y$ is an idempotent $E^2=E$ in~$\Zp[\Sym_n]$.

For (b), we need to relate permutations of $m$ letters to the symmetrizer
$Y$ on $n$ letters. Inside the diagram of $\lambda$, consider the ordinary
staircase with row lengths $m,m-1,\ldots,1$, as for instance in the shaded area of~\eqref{eq:Young}.
Mark the rightmost cell in each row of this staircase, numbering the marked
cells from $1$ to $m$ in order, say, from top to bottom. This identifies $\Sym_m$
with the subgroup of $\Sym_n$ that permutes those $m$ marked cells and fixes
all the other cells. We claim that for every $A\in R[\Sym_m]$ we have in~$R[\Sym_n]$
\begin{equation}
\label{eq:CAR}%
 C^- \cdot A \cdot R^+=\coeff{A}\cdot Y.
\end{equation}
For $A=1$ this is precisely the definition of~$Y$.
By linearity, it remains to prove that
\begin{equation*}
 C^-\sigma R^+=0\qquad\text{for every nonidentity }\sigma\in\Sym_m.
\end{equation*}
It suffices to prove this in~$\bbZ[\Sym_n]$.
This is a standard Young symmetrizer cancellation (cf.~the proof of~\cite[Lemma~4.23(1)]{FultonHarris91}) but we include the proof for completeness.
Every nonidentity permutation $\sigma$ of the marked cells must move some
marked cell $s$ to a strictly lower row, as there is exactly one marked cell
per row.
The cell $\sigma(s)$ then lies strictly to the left of~$s$.
\begin{equation*}
\begin{tikzpicture}[x=5.5mm,y=5.5mm]
  \foreach \r/\len/\stairs in {1/8/4,2/6/3,3/4/2,4/2/1}{
    \foreach \c in {1,...,\stairs}{
      \fill[black!12] (\c-1,-\r) rectangle ++(1,1);
    }
    \foreach \c in {1,...,\len}{
      \draw (\c-1,-\r) rectangle ++(1,1);
    }
  }
  \fill (2.5,-1.5) circle (1.7pt);
  \fill (.5,-3.5) circle (1.7pt);
  \node at (3.5,-.5) {$s$};
  \node at (1.5,-.5) {$t$};
  \node[font=\small] at (1.5,-2.5) {$\sigma s$};
  \draw[thick] (1,-1) rectangle (2,0);
  \draw[thick] (3,-1) rectangle (4,0);
  \draw[thick] (1,-3) rectangle (2,-2);
\end{tikzpicture}
\end{equation*}
Let $t$ be the cell in the row of $s$ and the column of~$\sigma(s)$.
In particular, $t$ is unmarked and hence fixed by~$\sigma$.
The transposition $\rho:=(s\ t)\in\Sym_n$ belongs to $\mathfrak R_\lambda$ as it preserves the row of~$s$ and fixes all others. Similarly, the transposition $\gamma:=\sigma\rho\sigma^{-1}=(\sigma(s)\ t)$ belongs to~$\mathfrak C_\lambda$.
Using~\eqref{eq:R-C} and~$\sgn(\gamma)=-1$, we get
\begin{equation*}
 C^-\sigma R^+=C^-\sigma\rho R^+
 =C^-\gamma\sigma R^+=-C^-\sigma R^+.
\end{equation*}
This holds in $\bbZ[\Sym_n]$, which is torsion-free, so~$C^-\sigma R^+=0$ as claimed. This proves~\eqref{eq:CAR}.

Finally, if $A\restr{x}=0$ on $x\potimes{m}$, its extension to $R[\Sym_n]$
also acts by zero on~$x\potimes{n}$. Applying the homomorphism~$(-)\restr{x}$ to the relation~\eqref{eq:CAR}
we get~$\coeff{A}\,Y\restr{x}=0$ in~$\End(x\potimes{n})$. Since $\coeff{A}$ acts
invertibly by assumption, we obtain $Y\restr{x}=0$, as desired.
\end{proof}

Returning to integral coefficients, for every $x\in\cK$ and $n\geq0$ put
\begin{equation*}
 \Img^\Sym_n(x)=\Img\bigl(\bbZ[\Sym_n]\too\Endcat{K}(x\potimes{n})\bigr).
\end{equation*}
In degree zero, $\Sym_0$ is trivial and $x\potimes{0}=\unit$, so
$\Img^\Sym_0(x)=\bbZ\cdot\id_{\unit}$ is cyclic.
We write $\mu(-)$ for the minimum number of generators of an abelian group.
Recall that $\mu(H)\leq\mu(G)$ for every subgroup $H$ of a finitely
generated abelian group~$G$.

\begin{Prop}\label[Prop]{Prop:finite}
For an object $x$ in a tensor category $\cK$,
the following are equivalent:
\begin{enumerate}[label=\textup{(\roman*)},leftmargin=*,ref=\roman*]
\item
\label{pr:few}%
The object $x$ is integrally Schur-finite in the sense of~\Cref{Def:finite}, that is, there exists~$n\geq 1$ such that~$\mu(\Img^\Sym_n(x))<n!$\,.
\smallbreak
\item
\label{pr:growth}%
There exists $C\ge 1$ such that
$\mu(\Img^\Sym_n(x))\leq C^n$ for all~$n\geq1$.
\smallbreak
\item\label{pr:pr}
\textup{(Permutation Relation.)} There exist $m\geq1$ and $A\in\bbZ[\Sym_m]$ such that
\begin{equation*}\label{eq:PR}
\coeff{A}=1\qquad\text{and}\qquad A\restr{x}=0.
\tag{PermRel}
\end{equation*}
%%%%%%
%%%%%\smallbreak
%%%%%\item\label{pr:idemp}%
%%%%%For every prime number~$p$, there exist $m_p\geq1$ and $E_{p}\in\Zp[\Sym_{m_p}]$ such that
%%%%%%
%%%%%\begin{equation*}
%%%%%E_p^2=E_p\,,\qquad\coeff{E_p}=1\qquadtext{and} (E_p)\restr{x}=0.
%%%%%\end{equation*}
%
\smallbreak
\item\label{pr:iso}
There exist $n\geq1$ and $P,Q\in\bbZ[\Sym_n]$ such that
\begin{equation*}
         \coeff{P}=1,\qquad QP=0\qquadtext{and} Q\restr{x}=\id_{x\potimes{n}}.
\end{equation*}
\end{enumerate}
\end{Prop}

\begin{proof}
\eqref{pr:few}\then\eqref{pr:pr}:
Choose a surjection $\bbZ^d\onto \Img^\Sym_n(x)$ with~$d<n!$ and a lift~$\varphi\colon \bbZ[\Sym_n]\to \bbZ^d$ of~$\bbZ[\Sym_n]\onto \Img^\Sym_n(x)$. Since $\bbZ^d$ is torsion-free,
the kernel of~$\varphi$ contains a nonzero element $A$ with relatively prime
coefficients. Then we have $A\restr{x}=0$, and the coefficients of~$A$ are precisely
$\coeff{\sigma^{-1}A}$ for~$\sigma\in\Sym_n$. A B\'ezout combination of
the~$\sigma^{-1}A$ gives~\eqref{eq:PR}.

\smallskip
\noindent\eqref{pr:pr}\then\eqref{pr:growth}:
If $m=1$, then~$x=0$. Assume $m\geq2$ and fix~$n\geq1$.
Let $S\subseteq\Sym_n$ consist of the permutations $\sigma$ for which
there does not exist a sequence of~$m$ indices
\begin{equation}\label{eq:decrease}
 i_1<\cdots<i_m \qquadtext{with} \sigma(i_1)>\cdots>\sigma(i_m).
\end{equation}
We claim that $S\restr{x}=\SET{\sigma\restr{x}}{\sigma\in S}$ generates $\Img^\Sym_n(x)$ and that~$|S|\leq(m-1)^{2n}$.

For the first assertion, index each
$\sigma\in\Sym_n$ by the tuple $(\sigma(1),\ldots,\sigma(n))$ in~$\bbN^n$.
For $\sigma\notin S$ we shall express $\sigma\restr{x}$ as a linear
combination of operators indexed by lexicographically smaller tuples
in~$\bbN^n$. This will allow us to argue by induction, starting with
the identity permutation, which belongs to~$S$.
Fix $\sigma\notin S$. Hence there exist $m$ indices $i_1<\ldots<i_m$ as in~\eqref{eq:decrease}.
Write the element in~\eqref{eq:PR} as~$A=1+\sum_{1\neq\tau\in\Sym_m}a_\tau\tau$.
For every $\tau\in\Sym_m$, define $\widetilde\tau\in\Sym_n$ by sending $i_j$ to
$i_{\tau(j)}$ for $j=1,\ldots,m$ and fixing all other positions. Applying~$A\restr{x}=0_{x\potimes{m}}$ to
the factors of $x\potimes{n}$ indexed by $i_1,\ldots,i_m$ and
composing on the left with $\sigma\restr{x}$ gives
\begin{equation}\label{eq:straighten}
 \sigma\restr{x}=-\sum_{\tau\neq1}a_\tau\,(\sigma\widetilde\tau)\restr{x}.
\end{equation}
For $\tau\neq1$, let $j\in\{1,\ldots,m\}$ be the smallest for which~$\tau(j)\neq j$.
Then $\tau(j)>j$ since $\tau$ fixes~$1,\ldots,j-1$.
By~\eqref{eq:decrease}, this gives $\sigma(i_j)>\sigma(i_{\tau(j)})$.
We claim that $\sigma\widetilde\tau<\sigma$ in the lexicographic order. Indeed,
$\sigma\widetilde\tau$ and $\sigma$ agree at every $i<i_j$,
whereas~$(\sigma\widetilde\tau)(i_j)=\sigma(i_{\tau(j)})<\sigma(i_j)$ by the above. By induction,
every term on the right of~\eqref{eq:straighten} belongs to the subgroup
generated by~$S\restr{x}$. By~\eqref{eq:straighten},
so does~$\sigma\restr{x}$. This proves the first assertion.

Let us bound~$|S|$. Fix~$\sigma\in S$. For each $1\le i\le n$, let $c_\sigma(i)$
be the largest $r\ge 1$ for which there exists an increasing sequence of length~$r$ ending at~$i$, with decreasing images
\begin{equation*}
 i_1<\cdots<i_r=i \qquadtext{with} \sigma(i_1)>\cdots>\sigma(i_r).
\end{equation*}
By definition of~$S$, we cannot do this with~$m$ indices, that is,~$1\leq c_\sigma(i)\leq m-1$.
If $i<j$ and $\sigma(i)>\sigma(j)$, we can append $j$ at the end of the sequence of indices $i_1<\cdots<i_r=i$
realizing $r=c_\sigma(i)$ to prove~$c_\sigma(j)\geq r+1$ and thus~$c_\sigma(i)\neq c_\sigma(j)$.
By contraposition, we have proved that $\sigma\colon \{1,\ldots,n\}\to \{1,\ldots,n\}$ is strictly increasing on each fiber of~$c_\sigma$.
Put~$d_\sigma=c_\sigma\circ\sigma^{-1}$. The pair $(c_\sigma,d_\sigma)$ of functions~$\{1,\ldots,n\}\to \{1,\ldots,m-1\}$
determines~$\sigma$, since for each $r\in\{1,\ldots,m-1\}$ the bijection on the two fibers
$\sigma\restr{c_\sigma\inv(r)}\colon c_\sigma^{-1}(r)\isoto d_\sigma^{-1}(r)$ is the unique
increasing bijection between these two sets.
Hence~$\mu(\Img^\Sym_n(x))\leq |S|\leq(m-1)^{2n}$.

\smallskip
\noindent\eqref{pr:growth}\then\eqref{pr:few}:
Choose $n\gg1$ with~$n!>C^n$.

\smallskip
\noindent\eqref{pr:pr}\then\eqref{pr:iso}:
Given a relation~\eqref{eq:PR} in degree $m$, apply Lemma~\ref{Lem:perm-proj}
for each prime number~$p$. We obtain integral operators $Y_{p,m}$
annihilating the corresponding tensor powers of $x$, with
$\coeff{Y_{p,m}}=1$ and $Y_{p,m}^2=\eta_{p,m}Y_{p,m}$ for an
integer $\eta_{p,m}$ prime to~$p$. The integers $\eta_{p,m}$ generate the unit ideal in~$\bbZ$.
Choose finitely many of these operators $Y_i$ with corresponding integers
$\eta_i$, and integers $a_i$ such that~$\sum_i a_i\eta_i=1$.
Take $n$ large enough and place the $Y_i$ on disjoint blocks of letters in a
common symmetric group~$\Sym_n$. Define
\begin{equation*}
                 P=\prod_iY_i\qquad\text{and}\qquad Q=1-\sum_i a_iY_i
\end{equation*}
in~$\bbZ[\Sym_n]$.
The block subgroups form a direct product, so~$\coeff{P}=\prod_i\coeff{Y_i}=1$.
The $Y_i$ commute and satisfy~$Y_iP=\eta_iP$. Hence~$QP=P-\sum_i(a_i\eta_i)P=0$. Since each $Y_i$
acts by zero on $x\potimes{n}$, we have~$Q\restr{x}=\id_{x\potimes{n}}$.

\smallskip
\noindent\eqref{pr:iso}\then\eqref{pr:pr}:
Since $Q\restr{x}=\id$, the relation $QP=0$ gives~$P\restr{x}=0$.
\end{proof}

At a prime~$p$, we can get an idempotent in~\eqref{eq:PR}, if we allow the identity coefficient to be any unit instead of just~$1$.
\begin{Cor}
\label[Cor]{Cor:finite}%
Suppose that $\cK$ is~$\Zp$-linear for a prime number~$p$. Then $x\in\cK$ is Schur-finite if and only if there exist $n\ge 1$ and~$E\in\Zp[\Sym_n]$ such that
\begin{equation*}\label{eq:PRE}\tag{IdempRel}%
E^2=E,\qquad \coeff{E}\in\Zp^{\times}\qquadtext{and} E\restr{x}=0.
\end{equation*}
\end{Cor}
\begin{proof}
If $x$ is Schur-finite, choose a relation~\eqref{eq:PR} in degree~$m$
by~\Cref{Prop:finite}. Then~\Cref{Lem:perm-proj} gives~\eqref{eq:PRE}
with $E=\eta_{p,m}\inv Y_{p,m}$, since $\coeff{E}=\eta_{p,m}\inv\in \Zp^\times$.
Conversely, given~\eqref{eq:PRE}, apply~\Cref{Lem:perm-proj}(b) with
$R=\Zp$ and~$A=E$. We obtain an \emph{integral} relation
$(Y_{p,n})\restr{x}=0$ with $\coeff{Y_{p,n}}=1$.
Thus~\eqref{eq:PR} holds and $x$ is Schur-finite by~\Cref{Prop:finite}.
\end{proof}

\begin{Rem}
\label[Rem]{Rem:finite/Q}%
In a $\bbQ$-linear idempotent-complete category, integral Schur-finiteness
agrees with classical Schur-finiteness in the sense of Deligne~\cite{Deligne02} and Mazza~\cite{Mazza04}.
Indeed, an integral relation~\eqref{eq:PR} gives a nonzero kernel
for the action of~$\bbQ[\Sym_m]$ on~$x\potimes{m}$. By split
semisimplicity this kernel contains a whole simple factor, hence a
Young idempotent. The corresponding Schur functor therefore vanishes
on~$x$. Conversely, if a Schur functor vanishes on~$x$, the associated
Young symmetrizer $Y\in\bbZ[\Sym_m]$ acts by zero on~$x\potimes{m}$.
Since $\coeff{Y}=1$, this gives~\eqref{eq:PR} directly.
\end{Rem}
\begin{Rem}
\label[Rem]{Rem:finite/field}%
Over a field~$k$ of positive characteristic~$p$, finiteness of the symmetric dimension
\cite[Definition~4.1(3)]{CoulembierEtingofOstrik23} means that
$k[\Sym_m]\to\Endcat{K}(x\potimes{m})$ has nonzero kernel for some~$m$.
A relation~\eqref{eq:PR} gives a nonzero element in that kernel, since its identity coefficient is~$1$.
Conversely, by~\cite[Lemma~4.10]{CoulembierEtingofOstrik23},
a nonzero kernel in some degree implies that the sum of all
permutations acts by zero in some (possibly larger) degree,
giving~\eqref{eq:PR}.
\end{Rem}

% --------------------------------------------------
\section{Tensor powers of direct sums}\label{sec:words}
% --------------------------------------------------

This short section is mostly notational. We compute the matrix entries of permutation operators on tensor powers of direct sums.
There is no deep mathematical subtlety about the permutation action of~$\Sym_n$ on~$(x_1\oplus\cdots \oplus x_\ell)\potimes{n}$ but confusion is quick to appear if we try to use phrases like ``on the factor~$x_{i_1}\otimes\cdots\otimes x_{i_n}$'' especially if some~$x_i=x_j$ or if some~$x_k$ are equal to~$\unit$. Also, we shall need to understand what happens for morphisms between $x_1\oplus\cdots \oplus x_\ell$ and some other sum~$y_1\oplus\cdots \oplus y_\ell$.

\begin{Not}
Let $L$ be a finite set (that we call an `alphabet') and let $\underline{x}=(x_i)_{i\in L}$
be a family of objects of~$\cK$ indexed by~$L$. The objects $x_i$
need not be distinct. Put
\[
x=\bigoplus_{i\in L}x_i
\]
and denote the inclusions and projections by
$\iota_i\colon x_i\to x$ and~$\pi_i\colon x\to x_i$.
A \emph{word} of length $n$ in the alphabet~$L$ is an $n$-tuple~$I\in L^n$.
To each such word $I=(i_1,\ldots,i_n)$ we associate the tensor product in~$\cK$
\begin{equation*}
 T_I(\underline{x}):=x_{i_1}\otimes\cdots\otimes x_{i_n}.
\end{equation*}
For example, if $L=\{0,1\}$ and $\underline{x}=(a,b)$, we have $T_{(1,0,1)}(a,b)=b\otimes a\otimes b$.
\end{Not}

By distributivity we have
\begin{equation}
\label{eq:distributivity}%
x\potimes{n}=\Big(\bigoplus_{i\in L}x_i \Big)\potimes{n}\cong\bigoplus_{I\in L^n}T_I(\underline{x})
\end{equation}
with inclusions and projections indexed by words~$I\in L^n$
\begin{align*}
 \iota_I&=\iota_{i_1}\otimes\cdots\otimes\iota_{i_n}\colon T_I(\underline{x})\too x\potimes{n},\\
 \pi_I&=\pi_{i_1}\otimes\cdots\otimes\pi_{i_n}\colon x\potimes{n}\too T_I(\underline{x}).
\end{align*}

The symmetric group $\Sym_n$ acts on words $I\in L^n$ by~$\sigma I=(i_{\sigma^{-1}(1)},\ldots,i_{\sigma^{-1}(n)})$.
Denote by $\sigma_I\colon T_I(\underline{x})\isoto T_{\sigma I}(\underline{x})$ the corresponding
isomorphism coming from the symmetry of the tensor. Naturality gives~$\sigma\restr{x}\circ \iota_I=\iota_{\sigma I}\circ \sigma_I$.
Consequently, for $A=\sum_{\sigma\in\Sym_n}a_\sigma\sigma\in R[\Sym_n]$,
the $(J,I)$-entry of $A\restr{x}\colon x\potimes{n}\to x\potimes{n}$ in the decomposition~\eqref{eq:distributivity} is
\begin{equation}\label{eq:word-entry}
 \pi_J\,A\restr{x}\,\iota_I
 =\sum_{\substack{\sigma\in\Sym_n\\\sigma I=J}}a_\sigma\,\sigma_I
 \colon T_I(\underline{x})\too T_J(\underline{x}).
\end{equation}
It is zero unless $I$ and $J$ have the same multiplicity of each letter~$i\in L$.
%%%%% Hence $A\restr{x}$ is block diagonal with respect to the decomposition by multiplicities.
If the letters of $I$ are all distinct,
only the identity fixes~$I$. The $(I,I)$-entry of $A\restr{x}$ is then~$\coeff{A}\,\id_{T_I(\underline{x})}$.

Let $\underline{y}=(y_j)_{j\in L}$ be another finite family (with the same alphabet) and put~$y=\bigoplus_{j\in L}y_j$. Let $M\colon x\to y$ be a morphism with matrix entries~$M_{j,i}\colon x_i\to y_j$. For $I=(i_1,\ldots,i_n)\in L^n$ and
$J=(j_1,\ldots,j_n)\in L^n$, the $(J,I)$-entry of
$M\potimes{n}\colon x\potimes{n}\to y\potimes{n}$ is
\begin{equation}
\label{eq:M^n_J,I}%
 \pi_J\,M\potimes{n}\,\iota_I
 =M_{j_1,i_1}\otimes\cdots\otimes M_{j_n,i_n}
 \colon T_I(\underline{x})\too T_J(\underline{y}).
\end{equation}

\begin{Lem}[Upper triangular matrices]\label[Lem]{lem:word-triangular}
With the above notation, suppose that $L$ is totally ordered and that $M\colon x\to y$
is upper triangular, i.e., $M_{j,i}=0$ for $j>i$, and let
$D=\bigoplus_{i\in L}M_{i,i}\colon x\to y$ be its diagonal part.
Then for every $A\in R[\Sym_n]$ we have
\begin{equation*}
 M\potimes{n}\circ(A\restr{x})=0
 \quad\Longrightarrow\quad D\potimes{n}\circ(A\restr{x})=0.
\end{equation*}
\end{Lem}
\begin{proof}
Number the letters of $L$ in increasing order and call $|I|=i_1+\cdots+i_n$ the `weight'
of a word~$I=(i_1,\ldots,i_n)$. In what follows, we write $I,J,K\in L^n$ for words.
Since permuting the letters of a word leaves
its weight unchanged,~\eqref{eq:word-entry} gives us that
\begin{equation}
\label{eq:upper-A}%
\textrm{the $(J,I)$-entry of }A\restr{x}\textrm{ vanishes
unless }|J|=|I|.
\end{equation}
Since $D$ is diagonal, so is~$D\potimes{n}$ (use~\eqref{eq:M^n_J,I} for~$M=D$).
Combining with~\eqref{eq:upper-A} we see that the $(J,I)$-entry of~$D\potimes{n}A\restr{x}$ vanishes unless~$|J|=|I|$, in which case it is
\begin{equation*}
\label{eq:upper-DA}%
\big(D\potimes{n}\big)_{J,J}\big(A\restr{x}\big)_{J,I}.
\end{equation*}
Hence it suffices to show that when $|J|=|I|$ this morphism~$\big(D\potimes{n}\big)_{J,J}\big(A\restr{x}\big)_{J,I}$ is also the $(J,I)$-entry of~$M\potimes{n}A\restr{x}=0$. A priori the $(J,I)$-entry of the composite~$M\potimes{n}A\restr{x}$ is
\begin{equation}
\label{eq:upper-sum}%
\sum_{K\in L^n}\big(M\potimes{n}\big)_{J,K}\big(A\restr{x}\big)_{K,I}.
\end{equation}
By~\eqref{eq:upper-A}, we can restrict to the sum over those~$K$ such that $|K|=|I|$ and thus $|K|=|J|$.
Since $M$ is upper triangular, the $(J,K)$-entry of $M\potimes{n}$, which is $M_{j_1,k_1}\otimes\cdots \otimes M_{j_n,k_n}$ by~\eqref{eq:M^n_J,I},
vanishes unless $j_r\leq k_r$ for every~$r=1,\ldots,n$.
Since we have $|J|=|K|$, these inequalities force~$J=K$.
So our sum~\eqref{eq:upper-sum} is indeed~$\big(M\potimes{n}\big)_{J,J}\big(A\restr{x}\big)_{J,I}=\big(D\potimes{n}\big)_{J,J}\big(A\restr{x}\big)_{J,I}$.
\end{proof}

% --------------------------------------------------
\section{Permanence properties of Schur-finiteness}
\label{sec:permanence}%
% --------------------------------------------------

We first record the permanence properties that depend only on the
tensor category. We then use the~\eqref{eq:TP} Axiom to prove closure under exact triangles.

\begin{Prop}\label[Prop]{Prop:permanence}
Schur-finiteness
is preserved by finite direct sums, tensor products, retracts,
duality and additive symmetric-monoidal functors.
Every invertible object is Schur-finite. Moreover,
conservative (\ie isomorphism-reflecting) tensor functors reflect
Schur-finiteness.
\end{Prop}
\begin{proof}
Let $x_0$ and~$x_1$ satisfy~\Cref{Prop:finite}\,\eqref{pr:growth} for constants~$C_0,C_1\ge 1$.

For tensor products, put $x=x_0\otimes x_1$. Under the canonical
identification
\begin{equation*}
 x\potimes{n}\cong x_0\potimes{n}\otimes x_1\potimes{n}
\end{equation*}
we have $\sigma\restr{x}=\sigma\restr{x_0}\otimes\sigma\restr{x_1}$
for every $\sigma\in\Sym_n$. Hence $\Img^\Sym_n(x)$ is contained
in the image of the homomorphism~$\Img^\Sym_n(x_0)\otimes_{\bbZ}\Img^\Sym_n(x_1)\too\Endcat{K}(x\potimes{n})$ given by tensoring.
By monotonicity of~$\mu$ under subquotients, we obtain
$\mu(\Img^\Sym_n(x))\leq\mu(\Img^\Sym_n(x_0))\cdot\mu(\Img^\Sym_n(x_1))\leq(C_0C_1)^n$.

For direct sums, put $x=x_0\oplus x_1$ and use the notation of
\Cref{sec:words} with $L=\{0,1\}$ and $\underline{x}=(x_0,x_1)$.
For every pair of words $I,J\in L^n$, consider the subgroup
\begin{equation*}
 G_{J,I}:=\bigl\{\pi_J f\iota_I\mid f\in\Img^\Sym_n(x)\bigr\}
 \subseteq\Homcat{K}(T_I(\underline{x}),T_J(\underline{x})).
\end{equation*}
Taking matrix entries gives an injective homomorphism~$\Img^\Sym_n(x)\lhook\joinrel\too\bigoplus_{I,J\in L^n}G_{J,I}$.
By monotonicity of~$\mu$, it suffices to bound~$\mu(G_{J,I})$.
By~\eqref{eq:word-entry}, we have $G_{J,I}=0$ unless $I$ and~$J$
contain the same number of zeros.
In that case, let $k$ be the number of zeros and put
$W=(0,\ldots,0,1,\ldots,1)$ with $k$ zeros.
Choose $\alpha,\beta\in\Sym_n$ with $\alpha I=W=\beta J$.
As $\sigma$ runs through the permutations carrying $I$ to~$J$,
the permutation $\beta\sigma\alpha^{-1}$ runs through the
stabilizer $\Sym_k\times\Sym_{n-k}$ of~$W$.
Thus, by~\eqref{eq:word-entry},
$\beta_J G_{J,I}\alpha_I^{-1}=G_{W,W}$
is generated by the morphisms
$\rho\restr{x_0}\otimes\tau\restr{x_1}$
for $(\rho,\tau)\in\Sym_k\times\Sym_{n-k}$.
Hence tensoring morphisms gives a surjection
\begin{equation*}
 \Img^\Sym_k(x_0)\otimes_{\bbZ}\Img^\Sym_{n-k}(x_1)
 \onto G_{W,W}\cong G_{J,I}.
\end{equation*}
Consequently, $\mu(G_{J,I})\leq C_0^k C_1^{n-k}\leq C^n$,
where $C=\max(C_0,C_1)$. Summing over the $4^n$ pairs of words~$(I,J)$
gives the desired bound
$\mu(\Img^\Sym_n(x))\leq(4C)^n$.

For retracts, duals and images by tensor functors, we test Schur-finiteness using~\eqref{eq:PR} in~\Cref{Prop:finite}\,\eqref{pr:pr}.
If $x$ is a retract of $y$, with inclusion $i\colon x\to y$ and
retraction $r\colon y\to x$, then~\eqref{eq:perm-natural} gives~$A\restr{x}=r\potimes{n}A\restr{y}i\potimes{n}$.
Under duality, the operator associated to
$A=\sum_\sigma a_\sigma\sigma$ becomes the operator associated to $\sum_\sigma
a_\sigma\sigma^{-1}$ on the dual power, after identifying the dual tensor factors
in their original order by symmetry. Both leave the identity coefficient
unchanged. Additive symmetric-monoidal functors preserve permutation operators.

For invertible objects, see~\Cref{Exa:invertible}.

For reflection, suppose that $F\colon\cK\to\cL$ is a conservative tensor functor and that
$F(x)$ is Schur-finite. Choose $P,Q\in\bbZ[\Sym_n]$ as in
\Cref{Prop:finite}\,\eqref{pr:iso} for~$F(x)$ in~$\cL$. Since
$F(Q\restr{x})=Q\restr{F(x)}=\id$, the
endomorphism $Q\restr{x}\colon x\potimes{n}\to x\potimes{n}$ is invertible.
Since $QP=0$, we have~$P\restr{x}=0$. Together with $\coeff{P}=1$,
this gives~\eqref{eq:PR} for~$x$ in~$\cK$.
\end{proof}

\begin{Rem}
\label[Rem]{Rem:finite-image}%
It follows from~\Cref{Prop:permanence} that if~$\cK$ is a tt-category of moderate growth then every Verdier quotient $\cK\onto \cK/\cJ$ by a tt-ideal~$\cJ$ remains of moderate growth.
Also, the idempotent-completion~$\cK^\natural$ is so, as every object of~$\cK^\natural$ is a direct summand of an object of~$\cK$.
Consequently, every localization $\cK(U)=(\cK/\cK_Z)^\natural$ for $U\subseteq\SpcK$ the complement of a Thomason~$Z$, for instance for~$U$ quasi-compact open, and every local category~$\cK_{\cP}=(\cK/\cP)^\natural$ remain of moderate growth.
Similarly, if~$F\colon \cK\to \cL$ is a separable extension, in the weak sense that every object of~$\cL$ is a direct summand of the image of an object of~$\cK$, then $\cL$ inherits moderate growth from~$\cK$.
Finally, if~$\cK_1,\ldots,\cK_n$ are of moderate growth then so is~$\cK_1\times\cdots\times\cK_n$ by additivity.
\end{Rem}

\begin{Prop}
\label[Prop]{Prop:Schur-local}%
Let $x\in\cK$ and suppose that $x_\cP$ is Schur-finite in every local category~$\cK_\cP$, for~$\cP\in\SpcK$. Then $x$ is Schur-finite. In particular, if every $\cK_{\cP}$ is of moderate growth then $\cK$ is of moderate growth.
\end{Prop}
\begin{proof}
We can use~\eqref{eq:PR} and the fact that if a morphism of~$\cK$ vanishes in~$\cK_{\cP}$ then it vanishes on a quasi-compact open neighborhood of~$\cP$. Hence we get an open cover~$\SpcK=\cup_{i\in I}U_i$ such that $x$ is Schur-finite in every~$\cK(U_i)$. Since $\SpcK$ is compact, we can assume~$I$ finite. We conclude using conservativity of $\cK\to \oplus_{i\in I}\cK(U_i)$.
\end{proof}

For 2-out-of-3 in exact triangles, we invoke Axiom~\eqref{eq:TP} of~\Cref{Def:tensor-axiom}.
As mentioned in the Introduction, this is a harmless axiom, as we shall verify in \Cref{app:TP}.

\begin{Thm}
\label[Thm]{Thm:triangle-closure}%
Suppose that $\cK$ satisfies~\eqref{eq:TP}.
Let $a\xto{f}b\xto{g}c\xto{h}\Sigma a$ be an
exact triangle with $a$ and $c$ Schur-finite.
Then~$b$ is Schur-finite.
\end{Thm}

\begin{proof}
By~\Cref{Prop:permanence}, the object~$a\oplus c$ is Schur-finite.
To apply~\eqref{eq:TP} we need an operator acting invertibly on~$(a\oplus c)\potimes{n}$. By~\Cref{Prop:finite}\,\eqref{pr:iso},
we can choose $P,Q\in\bbZ[\Sym_n]$ with
\begin{equation*}\label{eq:closure-pair}
 \coeff{P}=1,\qquad QP=0,\qquad
 Q\restr{a\oplus c}=\id_{(a\oplus c)\potimes{n}}.
\end{equation*}
By~\eqref{eq:TP},
$Q\restr{b}\colon b\potimes{n}\to b\potimes{n}$ is invertible.
But $Q\restr{b}\,P\restr{b}=(QP)\restr{b}=0$, which forces~$P\restr{b}=0$.
Since $\coeff{P}=1$, this gives us~\eqref{eq:PR} for~$b$.
\end{proof}

% --------------------------------------------------
\section{Exact triangles and residual nilpotence}
\label{sec:replacement}%
% --------------------------------------------------

In this section we start our work towards Nerves-of-Steel.
We prove the Residual Nilpotence \Cref{Thm:res-nilp-intro}
(restated as~\Cref{Thm:res-nilp}) without using~\eqref{eq:TP}. Along the way, we prove~\Cref{Cor:cone-relations} on permutation relations for cones,
which generalizes~\cite[Proposition~2.13]{Balmer10b} for morphisms between $\unit$ and a $\otimes$-invertible object.

A running theme will be the interaction of an exact triangle
\begin{equation}
\label{eq:triangle}%
 a\xto{f}b\xto{g}c\xto{h}\Sigma a
\end{equation}
with a morphism $t\colon v\to w$ such that~$t\otimes h=0$.
In discussions that depend on the chosen morphism~$t$, we sometimes call it \emph{the reference morphism}.

The first trick is an elementary use of exactness of the tensor, applied to the above situation.
In a vanishing composite of several morphisms, involving $f$ and~$g$, we can cancel copies of $f$ that appear on the left,
or copies of $g$ that appear on the right, at the cost of tensoring the remaining morphism with the reference morphism~$t$.
\begin{Lem}[Cancellation]
\label[Lem]{Lem:cancel}%
Consider the exact triangle~\eqref{eq:triangle} and a morphism
$t\colon v\to w$ with~$t\otimes h=0$. Consider three composable morphisms~$F$, $B$ and~$G$, such that $F\circ B \circ G=0$.
Assume that $F$ is a tensor product of $r$ copies of $f$ and identities,
and that $G$ is a tensor product of $s$ copies of $g$ and identities.
Then $t\potimes{(r+s)}\otimes B=0$.
\end{Lem}
\begin{proof}
First assume that $(f\otimes z)\circ B=0$ for some object~$z$ and some morphism~$B\colon d\to a\otimes z$.
Tensoring~\eqref{eq:triangle} with $z$ and applying the cohomological $\Hom_{\cK}(d,-)$ gives
a factorization
\begin{equation*}
 B\colon d\xto{B'}(\Sigma^{-1}c)\otimes z
 \xto{(\Sigma^{-1}h)\otimes z}a\otimes z
\end{equation*}
for some morphism~$B'$.
Thus $t\otimes B=0$ since $t\otimes\Sigma^{-1}h$ identifies with
$\Sigma^{-1}(t\otimes h)=0$ under the suspension isomorphisms.
This is the case~$(r,s)=(1,0)$.
One proves the case~$(r,s)=(0,1)$ similarly: If $B\circ(g\otimes z)=0$ then $t\otimes B=0$.
We have shown that we can remove one $f\otimes \id_z$ on the left, or one $g\otimes \id_z$ on the right, at the cost of tensoring what is left with~$t$ once.
Since
\[
 t\otimes(F\circ B\circ G)
 =(\id_w\otimes F)\circ(t\otimes B)\circ(\id_v\otimes G),
\]
we can repeat this argument and conclude by induction on~$r+s$.
\end{proof}

Here is the key interaction between permutation relations and exact triangles.

\begin{Lem}[Exact triangle replacement]\label[Lem]{Lem:replace}
Let $\cK$ be an $R$-linear tt-category and let
\begin{equation*}
 a\xto{f}b\xto{g}c\xto{h}\Sigma a
\end{equation*}
be exact. Let $t\colon v\to w$ be a morphism such that~$t\otimes h=0$.
Then for every $n\geq1$ and every~$A\in R[\Sym_n]$
\begin{equation}\label{eq:replace}
 A\restr{b}=0\quad\Longrightarrow\quad
 t\potimes{n}\otimes (A\restr{a\oplus c})=0.
\end{equation}
\end{Lem}
\begin{proof}
Assume that~$A\restr{b}=0$.

\smallskip
\noindent\emph{Step 1. A triangular matrix.}
Consider the morphisms
\begin{equation*}
 a\oplus b\xto{r=(f\;\;\id_b)}b
 \xto{s=\left(\begin{smallmatrix}\id_b\\g\end{smallmatrix}\right)}b\oplus c.
\end{equation*}
Since $gf=0$, the composite is upper-triangular
\begin{equation*}\label{eq:sr}%
 sr=\begin{pmatrix}f&\id_b\\0&g\end{pmatrix}\colon (a\oplus b)\to (b\oplus c).
\end{equation*}
Applying naturality~\eqref{eq:perm-natural} to $r\colon a\oplus b\to b$ gives
\begin{equation}\label{eq:aux-1}%
 0=s\potimes{n}\,(A\restr{b})\,r\potimes{n}=(sr)\potimes{n}\,(A\restr{a\oplus b}).
\end{equation}
Since $sr$ is triangular with diagonal
part $f\oplus g$, applying~\Cref{lem:word-triangular} to~\eqref{eq:aux-1} gives
\begin{equation*}
\label{eq:(f+g)A}%
 0=(f\oplus g)\potimes{n}\,(A\restr{a\oplus b}).
\end{equation*}
Factor $f\oplus g$ as $(f\oplus \id_c)\circ(\id_a\oplus g)$ and apply naturality~\eqref{eq:perm-natural} again to get
\begin{equation}\label{eq:diag}
 0=(f\oplus\id_c)\potimes{n}\,(A\restr{a\oplus c})\,(\id_a\oplus g)\potimes{n}.
\end{equation}

\smallskip
\noindent\emph{Step 2. Cancellation.}
To compute the matrix entries of~\eqref{eq:diag}, we use the notation
of~\Cref{sec:words} with alphabet $L=\{0,1\}$ and~$(x_0,x_1)\in\{(a,b),(a,c),(b,c)\}$. Thus $T_I(x_0,x_1)$ is the summand of
$(x_0\oplus x_1)\potimes{n}$ corresponding to the word~$I$.

Fix words $I,J\in L^n$ and let
$B\colon T_I(a,c)\to T_J(a,c)$ be the $(J,I)$-entry of~$A\restr{a\oplus c}$.
We must show that~$t\potimes{n}\otimes B=0$. By~\eqref{eq:word-entry}
we may assume that the words $I$ and $J$ contain the same number of occurrences of the letter~$1\in L$. Call this number~$k$.
By~\eqref{eq:M^n_J,I}, the two outer maps in~\eqref{eq:diag} are
diagonal. Hence the $(J,I)$-entry of~\eqref{eq:diag} says that the following composite is zero
\begin{equation*}
 T_I(a,b)\xto{G_I}T_I(a,c)\xto{B}
 T_J(a,c)\xto{F_J}T_J(b,c)
\end{equation*}
where $G_I$ applies $g\colon b\to c$ at the $k$ occurrences
of $1$ in $I$, and $F_J$ applies $f\colon a\to b$ at the $n-k$
occurrences of $0$ in~$J$, and all other $\otimes$-factors in~$F_J$ and~$G_I$ are identities.
Applying~\Cref{Lem:cancel} to $F=F_J$ and~$G=G_I$, with~$r=n-k$ and~$s=k$, gives
$t\potimes{n}\otimes B=0$, proving~\eqref{eq:replace}.
\end{proof}

The advantage of an idempotent $E=E^2\in R[\Sym_n]$ is that
$t\otimes E\restr{x}=0$ means that $t$ vanishes on the direct summand
cut out by $E\restr{x}$ (in the idempotent-completion).
This is particularly useful if the reference morphism~$t$ is nowhere $\otimes$-nilpotent (\Cref{Def:res-nilp}).

\begin{Cor}[Idempotent relations]
\label[Cor]{Cor:replace-idem}%
Let $\cK$ be $R$-linear, let~$a\xto{}b\xto{}c\xto{h}\Sigma a$ be exact and let~$t\colon v\to w$ be a morphism such that $t\otimes h=0$.
Suppose moreover that~$t$ is nowhere $\otimes$-nilpotent. Then for every idempotent
$E\in R[\Sym_n]$ and every auxiliary object $z\in\cK$ we have
\begin{equation}\label{eq:replace-idem}
 E\restr{b\oplus z}=0\quad\Longrightarrow\quad E\restr{a\oplus c\oplus z}=0.
\end{equation}
\end{Cor}
\begin{proof}
Suppose that~$E\restr{b\oplus z}=0$. Add the split exact triangle
$0\to z\xto{\id}z\to0$ to the given exact triangle~\eqref{eq:triangle}.
The new connecting morphism $(h\;\;0)\colon c\oplus z\to\Sigma a$
is still annihilated by tensoring with~$t$. Hence~\Cref{Lem:replace}
gives $t\potimes{n}\otimes e=0$ for~$e=E\restr{a\oplus c\oplus z}$.
If~$\cK$ is idempotent-complete (which we could assume from the start), this forces~$e=0$.
Otherwise, split $e$ in the idempotent-completion~$\cK^\natural$ and let $d$ be
its image. Then~$t\potimes{n}\otimes d=0$. Although $d$ need not belong
to~$\cK$, we have $d\oplus\Sigma d\simeq\cone(1-e)$ in~$\cK^\natural$,
and the latter belongs to~$\cK$.
Since $t\potimes{n}\otimes(d\oplus\Sigma d)=0$, nowhere nilpotence
gives~$d\oplus\Sigma d=0$. Thus $d=0$ and~$e=0$.
\end{proof}

\begin{Cor}[Cone relations]\label[Cor]{Cor:cone-relations}
In an $R$-linear tt-category, consider an exact triangle
\begin{equation*}
 \unit\xto{f}u\xto{g}c\xto{h}\Sigma\unit
\end{equation*}
involving the tensor-unit~$\unit$. Suppose that $A\in R[\Sym_n]$ satisfies $A\restr{u}=0$. Then
\begin{equation*}
 f\potimes{n}\otimes (A\restr{\unit\oplus c})=0.
\end{equation*}
For $n\geq2$, if~$A=\sum_{\sigma\in\Sym_n}a_\sigma\sigma$, define $B\in R[\Sym_{n-1}]$ by restricting~$A$ to the first letters, that is,
$B:=\sum_{\sigma(n)=n}a_\sigma\,\sigma|_{\{1,\ldots,n-1\}}$.
Note that $\coeff{A}=\coeff{B}$.
Then we further have
\begin{equation*}
f\potimes{n}\otimes (B\restr{c})=0.
\end{equation*}
\end{Cor}
\begin{proof}
We have $f\otimes h=0$ since it identifies with $(\Sigma f)h=0$ under
the unit and suspension isomorphisms (up to sign).
\Cref{Lem:replace} applied to~$t=f$ gives $f\potimes{n}\otimes A\restr{\unit\oplus c}=0$. For the second assertion, use the notation
of~\Cref{sec:words} with $L=\{0,1\}$ and~$\underline{x}=(\unit,c)$.
Take the word~$I=(1,\ldots,1,0)$ and expand the $(I,I)$-entry of~$f\potimes{n}\otimes(A\restr{\unit\oplus c})=0$.
By~\eqref{eq:word-entry}, the permutations contributing to the $(I,I)$-entry
of $A\restr{\unit\oplus c}$ are precisely those fixing the last position.
Under the identification $T_I(\unit,c)=c\potimes{(n-1)}\otimes\unit
\cong c\potimes{(n-1)}$, this $(I,I)$-entry is~$B\restr{c}$.
\end{proof}

\begin{Rem}
For example, if the (unnormalized) antisymmetrizer in degree $n$ vanishes
on $u$, the antisymmetrizer in degree $n-1$ on $c$ is annihilated by~$f\potimes{n}$. The same holds for symmetrizers. If
$(12)\restr{u}=\epsilon\cdot\id_{u\otimes u}$ with $\epsilon\in\End(\unit)$ a
central unit, take $R=\End(\unit)$ and~$A=1-\epsilon^{-1}(12)$. The
corresponding $B$ in degree one is the identity, so the corollary gives
$f\potimes{2}\otimes c=0$, recovering~\cite[Proposition~2.13]{Balmer10b}.
\end{Rem}

We now turn to the goal of this section.
\begin{Thm}
\label[Thm]{Thm:res-nilp}%
Suppose that our tt-category $\cK$ is local and let~$f\colon \unit\to x$ be a morphism to a Schur-finite object~$x$.
Then $f$ or its homotopy fiber is residually $\otimes$-nilpotent. In other words, if
\begin{equation*}%\label{eq:triangle}
y\xto{g}\unit\xto{f}x\xto{h}\Sigma y
\end{equation*}
is an exact triangle, then $f$ or~$g$ is $\otimes$-nilpotent on some non-zero object.
\end{Thm}

\begin{proof}
Since $\cK$ is local, the ring $\Endcat{K}(\unit)$ is local~\cite{Balmer10b}.
Let $p$ be its residue characteristic if positive, or any prime number
otherwise. In any case, $\cK$ is $\Zp$-linear.

Suppose, \textsl{ab absurdo}, that both $f\colon\unit\to x$ and
$g\colon y\to\unit$ are nowhere $\otimes$-nilpotent.

Let us exploit Schur-finiteness of~$x$. By~\Cref{Cor:finite}, we have an idempotent $E=E^2\in\Zp[\Sym_n]$ with $E\restr{x}=0$ and~$\coeff{E}\in\Zp^\times$.
Consider for~$k\ge 0$ the condition (on~$k$)
\begin{equation}\label{eq:maximal-k}
E\restr{x\oplus(\unit^{\oplus k})}=0.
\end{equation}
It holds for~$k=0$.
We are going to show that~\eqref{eq:maximal-k} holds for all~$k\ge 0$ and then derive a contradiction.
Suppose that~\eqref{eq:maximal-k} holds for some~$k\ge 0$ and let us prove it for~$k+1$.
The identity $fg=0$ gives $f\otimes g=0=g\otimes f$.
Rotate the given exact triangle to
\begin{equation*}
 \unit\xto{f}x\xto{h}\Sigma y
                         \xto{-\Sigma g}\Sigma\unit.
\end{equation*}
Since $f\otimes(-\Sigma g)=0$, applying~\Cref{Cor:replace-idem}
to~\eqref{eq:maximal-k} with reference morphism $t=f$
and auxiliary object~$z=\unit^{\oplus k}$ gives us
\begin{equation}\label{eq:first-rotation}
 E\restr{\Sigma y\oplus(\unit^{\oplus(k+1)})}=0.
\end{equation}
Rotate the exact triangle once more:
\begin{equation*}
 x\xto{h}\Sigma y\xto{-\Sigma g}\Sigma\unit
                         \xto{-\Sigma f}\Sigma x.
\end{equation*}
Since $g\otimes(-\Sigma f)=0$, applying~\Cref{Cor:replace-idem} again, but this time
to~\eqref{eq:first-rotation} with reference morphism $t=g$
and auxiliary object~$z=\unit^{\oplus(k+1)}$ gives
\begin{equation}\label{eq:second-rotation}
 E\restr{x\oplus\Sigma\unit\oplus(\unit^{\oplus(k+1)})}=0.
\end{equation}
By naturality~\eqref{eq:perm-natural}, vanishing of a permutation operator passes to retracts, giving us
$E\restr{x\oplus(\unit^{\oplus(k+1)})}=0$. This proves the induction step and therefore~\eqref{eq:maximal-k} holds for all~$k\in \bbN$.
By~\eqref{eq:perm-natural} again, we can pass to retracts, and get in particular~$E\restr{\unit^{\oplus n}}=0$.
We use~\Cref{sec:words} for~$L=\{1,\ldots,n\}$. Only the identity permutation $1\in\Sym_n$ fixes the word~$I=(1,\ldots,n)$.
By~\eqref{eq:word-entry}, the $(I,I)$-entry of $E\restr{\unit^{\oplus n}}$
is~$\coeff{E}\,\id_{\unit}\neq0$, a contradiction.
\end{proof}

%%%%%\begin{Rem}
%%%%%Only the $n$-th tensor powers of $f\colon\unit\to x$ and
%%%%%$g\colon y\to\unit$ are used, where $n$ is the degree of~$E$.
%%%%%In particular, one of those tensor powers annihilates a nonzero object:
%%%%%otherwise both applications of~\eqref{eq:replace-idem} would still hold.
%%%%%For a normalized relation in degree $m$, Lemma~\ref{Lem:perm-proj}
%%%%%gives~$n=(p-1)m(m+1)/2$. Over $\bbQ$ we can take~$n=m$.
%%%%%Indeed, the nonzero kernel of the action of $\bbQ[\Sym_m]$ contains
%%%%%a simple block by split semisimplicity, hence a normalized Young
%%%%%symmetrizer with nonzero identity coefficient. The conclusion does not assert that exactly one of the two morphisms
%%%%%is residually $\otimes$-nilpotent. Locality is used only to ensure $\Zp$-linearity for some prime
%%%%%number~$p$. The argument works in any nonzero tt-category with a
%%%%%permutation idempotent annihilating $x$ whose identity coefficient acts
%%%%%invertibly (and whose coefficient ring acts centrally on the category).
%%%%%Once such an idempotent is available, no rigidity is needed in the proof.
%%%%%\end{Rem}

% --------------------------------------------------
\section{Nerves-of-Steel}
\label{sec:NoS}%
% --------------------------------------------------

In this final section, we prove our Main \Cref{Thm:NoS-intro} (in the form of \Cref{Thm:NoS}).
\begin{Rem}
\label[Rem]{Rem:res-nilp}%
For every homological prime~$\cH\in\SpchK$, we have a `residue category'~$\AH:=(\mK)/\cH$ and a cohomological tensor functor~$\bar\yon_\cH\colon \cK\to \AH$ composed of Yoneda and Gabriel. We often abbreviate it~$x\mapsto \bar{x}$ when $\cH$ is clear from context.

In a local category $\cK$, a morphism $f\colon v\to w$ is residually $\otimes$-nilpotent (\Cref{Def:res-nilp}) if and only if there exists $n\geq1$
such that $f\potimes{n}$ vanishes in~$\AH$ for every homological
prime~$\cH\in\pi_{\cK}\inv(0)$ above the unique closed point~$(0)$ of~$\SpcK$.
Indeed, if
$f\potimes{n}\otimes z=0$ for some $z\neq0$, the image~$\bar{z}$ of $z$ in such a quotient is nonzero and $\otimes$-flat, so the Serre $\otimes$-ideal~$\Ker(\bar{z}\otimes-)$ is proper,
hence zero by maximality of~$\cH$. Thus $\bar z\otimes-$ is exact
and faithful, so $\bar f\potimes{n}=0$.
Conversely, apply the Nilpotence Theorem with parameter~\cite[Corollary~4.4]{Balmer20a} to the morphism~$f\potimes{n}$ and the closed subset~$W=\{(0)\}$.
This produces an object~$z$ with~$W\subseteq\supp(z)$, in particular~$z\neq0$, on which $f\potimes{n}$ is nilpotent.

Of course~$f$ is residually $\otimes$-nilpotent if and only if  $f\potimes{\ell}$ is, for some~$\ell\ge 1$.
\end{Rem}
We deduce Nerves-of-Steel from~\Cref{Thm:res-nilp} as in~\cite[Theorem~A.1]{Balmer20b}. We provide the proof for completeness, without requiring a `big' ambient tt-category~$\cat{T}$.

\begin{Lem}
\label[Lem]{Lem:loc-nos}%
Let $\cK$ be a local rigid tt-category.
The following are equivalent:
\begin{enumerate}[label=\textup{(\roman*)},leftmargin=*,ref=\roman*]
\item
\label{it:loc-nos-1}%
For every exact triangle
$y\xto{g}\unit\xto{f}x\to\Sigma y$, either
$f$ or~$g$ is residually $\otimes$-nilpotent.
\smallbreak
\item
\label{it:loc-nos-2}%
There is exactly one homological prime~$\cH\in\SpchK$ such that~$\pi_\cK(\cH)=(0)$.
\end{enumerate}
\end{Lem}
\begin{proof}
\eqref{it:loc-nos-2}\then\eqref{it:loc-nos-1}:
Let $\cH\in\SpchK$ be the unique homological prime above~$(0)$.
Suppose that $g\colon y\to\unit$ is nowhere $\otimes$-nilpotent.
By~\Cref{Rem:res-nilp}, no tensor power of
$\bar g\colon\bar y\to\bar\unit$ vanishes. Thus $\bar\unit$ does not belong to
\begin{equation}\label{eq:nil-g}
 \Nil(\bar g):=
 \SET{N\in\AH}{\bar g\potimes{n}\otimes N=0\text{ for some }n\geq1}.
\end{equation}
This is a Serre $\otimes$-ideal
by~\cite[Lemma~4.18]{BalmerKrauseStevenson19}, since the target
$\bar\unit$ of $\bar g$ is $\otimes$-flat. By maximality of~$\cH$
we have $\Nil(\bar g)=0$.
Now $g\otimes f=fg=0$ easily gives $\bar g\otimes\Img(\bar f)=0$, using again that the target of~$\bar{g}$ is $\otimes$-flat. Thus $\Img(\bar f)$ belongs
to~$\Nil(\bar{g})=0$, so $\bar f=0$. By~\Cref{Rem:res-nilp},
$f\colon\unit\to x$ is residually $\otimes$-nilpotent.

\smallskip
\noindent\eqref{it:loc-nos-1}\then\eqref{it:loc-nos-2}:
By surjectivity of~$\pi_\cK$, choose a homological prime~$\cH$ above~$(0)$.
We claim that
\begin{equation}\label{eq:B}
 \cH=\SET{M\in\mK}{\yon(f)\otimes M=0\text{ for some nowhere $\otimes$-nilpotent }f\colon\unit\to x}.
\end{equation}

First, let $f\colon\unit\to x$ be nowhere $\otimes$-nilpotent. We claim that no
tensor power of $\bar f\colon\bar\unit\to\bar x$ vanishes in~$\AH$. Indeed,
complete $f\potimes{r}$ to an exact triangle in~$\cK$
\begin{equation*}
 y\xto{g}\unit\xto{f\potimes{r}}x\potimes{r}\too\Sigma y.
\end{equation*}
Since we assume $f\potimes{r}$ is nowhere $\otimes$-nilpotent, \eqref{it:loc-nos-1} tells us that $g$ must be residually $\otimes$-nilpotent. Hence~$\bar{g}\colon \bar{y}\to\bar{\unit}$ is $\otimes$-nilpotent in~$\AH$. In particular $\bar{g}$ cannot be onto. So~$\bar{f}\potimes{r}\neq 0$.
In other words, we proved that $\bar\unit\notin\Nil(\bar f)$ in~$\AH$. As in~\eqref{eq:nil-g},
this~$\Nil(\bar f)$ is a Serre $\otimes$-ideal since $\bar x$ is $\otimes$-flat.
By maximality of~$\cH$, we have $\Nil(\bar f)=0$.
Hence $\yon(f)\otimes M=0$ implies $\bar M=0$, proving the inclusion
$\supseteq$ in~\eqref{eq:B}.

Conversely, let $M\in\cH$. Write $M\simeq\Img(\yon(m))$ for some morphism
$m\colon v\to w$ and complete its adjoint~$g\colon w^\vee\otimes v\to\unit$ to an exact triangle in~$\cK$
\begin{equation*}
 w^\vee\otimes v\xto{g}\unit\xto{f}x\too\Sigma(w^\vee\otimes v).
\end{equation*}
Since $\bar m=0$, we have $\bar g=0$ as well. Thus $\bar f\colon\bar\unit\to\bar x$
is monic, as are all its tensor powers by $\otimes$-flatness of~$\bar x$.
Hence $f\colon\unit\to x$ is nowhere $\otimes$-nilpotent by~\Cref{Rem:res-nilp}.
By adjunction, $fg=0$ gives $m\otimes f=0$. Applying Yoneda, the following composite vanishes in~$\mK$
\begin{equation*}
 \yon(v)\onto M\xto{M\otimes\yon(f)}M\otimes\yon(x)\into\yon(w)\otimes\yon(x).
\end{equation*}
The last arrow is monic by $\otimes$-flatness of~$\yon(x)$.
Thus $M\otimes\yon(f)=0$, proving~\eqref{eq:B}.

Since the right-hand side of~\eqref{eq:B} is independent of~$\cH$,
uniqueness follows.
\end{proof}

\begin{Rem}
When $\pi_\cK$ is bijective, formula~\eqref{eq:B} gives an explicit inverse.
For each $\cP\in\SpcK$, apply~\eqref{eq:B} in~$\cK/\cP$ and take the
preimage of the resulting homological prime under the induced functor
$\mK\to\mathrm{mod}\text{-}(\cK/\cP)$.
\end{Rem}

\begin{Thm}[Nerves-of-Steel]
\label[Thm]{Thm:NoS}%
Let $\cK$ be a rigid tensor-triangulated category of moderate
growth~(\Cref{Def:finite}). Then $\pi_{\cK}\colon \SpchK\to \SpcK$ is a bijection.
\end{Thm}
\begin{proof}
For $\cP\in\SpcK$ the Verdier quotient $\cL=\cK/\cP$ is rigid, local and
of moderate growth (\Cref{Rem:finite-image}). By~\cite[Proposition~2.9
and Corollary~3.6]{Balmer20a}, abelian localization identifies
$\pi_\cK^{-1}(\cP)$ with~$\pi_\cL^{-1}(0)$. The latter is a singleton
by~\Cref{Thm:res-nilp,Lem:loc-nos}.
\end{proof}

% --------------------------------------------------
\appendix
% --------------------------------------------------
\section{The Tensor-Power Axiom in models}
\label[App]{app:TP}%

We explain why assuming~\eqref{eq:TP} does not shrink the class of examples.
We only outline a proof for derivators and give a more detailed argument for $\infty$-categories.

\begin{Rem}[Derivators]\label[Rem]{Rem:tp-derivator}
Let us see why~\eqref{eq:TP} holds in the base of a strong stable symmetric monoidal derivator~$\mathbb{D}$.
Lift $f\colon a\to b$ to a coherent arrow~$u\in \mathbb{D}([1])$ with cone~$c$.
We filter the cube $[1]^n$ by the number of coordinates equal to~$1$.
Left Kan extension of $u^{\boxtimes n}\in\mathbb{D}([1]^n)$ along the
sum $s\colon[1]^n\to[0,n]$ gives an $\Sym_n$-equivariant filtration
$(F_0\to F_1\to\cdots\to F_n)=s_!(u^{\boxtimes n})$ of~$b\potimes n$.
With $F_{-1}=0$, one can construct an $\Sym_n$-equivariant isomorphism
\begin{equation*}
\cone(F_{k-1}\to F_k)
\simeq
\bigoplus_{\substack{S\subseteq\{1,\ldots,n\}\\ |S|=k}}
\bigotimes_{i=1}^n
\begin{cases}
c & \text{if } i\in S,\\
a & \text{if } i\notin S
\end{cases}
\end{equation*}
using~\cite[Theorem~8.25]{BeckertGroth18}. Summing over~$k$, we obtain an
$\Sym_n$-equivariant isomorphism
\begin{equation*}\label{eq:der-layers}
 \bigoplus_{k=0}^n\cone(F_{k-1}\to F_k)\simeq(a\oplus c)\potimes n.
\end{equation*}
Thus invertibility of $A\restr{a\oplus c}$ implies invertibility of~$A$ on each
$\cone(F_{k-1}\to F_k)$, hence invertibility on each~$F_k$, by induction on~$k$, from the trivial~$F_{-1}=0$ to the desired~$F_n=b\potimes{n}$.
\end{Rem}

As most readers are more familiar with $\infty$-categories, we give more details in this case.
\begin{Thm}\label[Thm]{Thm:tp-model}
Let $\cC$ be a symmetric monoidal stable $\infty$-category whose tensor
product is exact in each variable. Then $\Ho(\cC)$ satisfies
Axiom~\eqref{eq:TP} of~\Cref{Def:tensor-axiom}.
\end{Thm}

\begin{proof}
Passing to $\Ind(\cC)$, we may assume that $\cC$ is presentable
and that $\otimes$ preserves colimits in each variable.
Let $\mathcal F\subseteq\Fun(\bbZ,\cC)$ be the full subcategory of bounded-below
filtrations, i.e., those \mbox{$X_\bullet=(\cdots\to X_{i-1}\to X_i\to X_{i+1}\to\cdots)$} with $X_i\simeq0$ for~$i\ll0$. Put
\begin{equation}\label{eq:app-UG}
 U(X):=\colim_i X_i,\qquad
 \gr_i(X):=\cofib(X_{i-1}\to X_i),\qquad
 G(X):=\bigoplus_i\gr_i(X).
\end{equation}
Both $U$ (\emph{underlying object}) and $G$ (\emph{total graded object}) are exact.
Moreover, $G$ is conservative since $G(X)\simeq0$ forces each $\gr_i(X)$
to vanish, all transition maps to be invertible and hence $X\simeq0$ by boundedness below.
Equip filtrations and graded objects with Day convolution induced by
addition on~$\bbZ$. Bounded-below filtrations are closed under this tensor
product since lower bounds add. By Raksit~\cite[Notation~3.1.1 and
Proposition~3.2.9]{RaksitGr}, the associated graded functor
$\gr\colon X\mapsto(\gr_i(X))_{i\in\bbZ}$
is symmetric monoidal (reverse the indices).
Taking colimits and direct sums, respectively, gives canonical isomorphisms
\begin{align}
 u_X\colon \quad U(X\potimes n)&\simeq\colim_{I\in\bbZ^n}\bigotimes_{r=1}^n X_{i_r}
 \simeq U(X)\potimes n,\label{eq:app-u}
 \\
 g_X\colon \quad G(X\potimes n)&\simeq
 \bigoplus_{I\in\bbZ^n}\bigotimes_{r=1}^n\gr_{i_r}(X)
 \simeq G(X)\potimes n.\label{eq:app-g}
\end{align}
In~\eqref{eq:app-u} we compose left Kan
extensions along $\bbZ^n\xto{s}\bbZ\to *$, where $s(I)=|I|=\sum_r i_r$.
Both $u_X$ and $g_X$ are $\Sym_n$-equivariant, with $\sigma$ acting on
the middle terms by permuting the indices and the corresponding tensor
factors. Indeed, $s\circ\sigma=s$ and $\gr$ is symmetric monoidal.
By additivity we obtain in~$\Ho(\cC)$ for every
$A\in\bbZ[\Sym_n]$
\begin{align}
 u_X\,U(A\restr X)&=(A\restr{U(X)})\,u_X\quadtext{and}\label{eq:app-op-u}\\
 g_X\,G(A\restr X)&=(A\restr{G(X)})\,g_X.\label{eq:app-op-g}
\end{align}

Given an exact triangle $a\xto{f}b\to c\to\Sigma a$ in~$\Ho(\cC)$,
lift $f\colon a\to b$ to~$\cC$ and take
\begin{equation*}
 X=(\cdots\to0\to a\xto{f}b\xto{\id}b\xto{\id}\cdots),
 \qquad U(X)\simeq b,\quad G(X)\simeq a\oplus c.
\end{equation*}
Since $g_X$ and $u_X$ are invertible, invertibility of $A\restr{a\oplus c}$
implies that of $G(A\restr X)$ by~\eqref{eq:app-op-g}, of $A\restr X$
by conservativity of~$G$, and of $A\restr b$ by~\eqref{eq:app-op-u}.
\end{proof}

% --------------------------------------------------

%\bibliographystyle{alpha}
%\bibliography{TG-articles}

% --------------------------------------------------

\end{document}